\documentclass[11pt]{amsart}
\usepackage{amssymb,mathrsfs,bm,graphicx,geometry,mathtools,url} 
\usepackage[backref=page]{hyperref}
\usepackage[textsize=tiny]{todonotes}

\title{Statistics of nondiagonalizable integer matrices}
\author[M. Afifurrahman]{Muhammad Afifurrahman}
\author[W. B. Wicaksono]{Wildan Bagus Wicaksono}

\address[MA]{Department of Mathematical Sciences, Ulsan National Institute of Science and Technology, 50 UNIST-gil, Ulsan 44919, South Korea}
\email{afifurrahman@unist.ac.kr}
\address[WBW]{Department of Mathematics, Universitas Brawijaya, Malang 65145, East Java, Indonesia}
\email{wildanbagus@student.ub.ac.id}

\thanks{
MA is supported by the National Research Foundation of Korea (NRF) grant funded by the Korea government (MSIT) (No. RS-2025-02262988).}

\def\cM{{\mathcal M}}

\def \Z {{\mathbb Z}}

\newcommand{\rank}{\operatorname{rank}}

\newcommand{\SL}{\operatorname{SL}}

\newtheorem{theorem}{Theorem}
\newtheorem{lemma}[theorem]{Lemma}

\newtheorem{corollary}[theorem]{Corollary}

\newtheorem{proposition}[theorem]{Proposition}

\theoremstyle{remark}

\numberwithin{equation}{section}
\numberwithin{theorem}{section}
\numberwithin{table}{section}
\numberwithin{figure}{section}
\begin{document}

\begin{abstract}We provide new results on the number of nondiagonalizable integer matrices of size $n\times n$ and of bounded height $H$. In particular, we obtain an asymptotic formula for the number of such matrices of size $2\times 2$. Building on our arguments for this problem, we also derive asymptotic formulas for the number of $2\times 2$ matrices with a given eigenvalue or a given characteristic polynomial. As corollaries, we obtain new asymptotic results on the statistics of the restricted divisor function.
\end{abstract}
\maketitle

\section{Introduction}
\subsection{Background and results} 
This paper considers a problem on the arithmetic statistics of the set $\cM_n(\Z)$ of $n\times n$ integer matrices. Within this line, we are interested in the distribution of matrices in $\cM_n(\Z)$ that satisfy certain properties, by study the number of matrices of bounded norm (with respect of a parameter $H$) that satisfy certain property, as $H\to \infty$. In this work, we let the set \[
\cM_n(\Z;H) \coloneqq \{A\in \cM_n(\Z) \colon |a_{i,j}|\le H \text{ for } i,j=1,\dots,n\},
\] which corresponds to the matrices in $\cM_n(\Z)$ whose sup-norm is at most $H$.

There have been many recent works studying various aspects of the statistics of $\cM_n(\Z)$, such as matrices with a fixed determinant (\cite{DRS,K,Shp} for general $n\times n$ matrices,~\cite{Afif3,CM25,CM26,DHP,GG1,GG2})
for $2\times 2$ matrices) or rank~\cite{K2}, or  characeristic polynomial~\cite{BGS,EMS, G2,Hab,HOS,LSZ,OS,Uri}. 

In this preprint we are going to discuss statistics of nondiagonalizable matrices, following the works of Hetzel--Liew--Morrison~\cite{HLM} and Ostafe--Shparlinski~\cite{OS}
Let $R_n(H)$ and $N_n(H)$ denote the number of matrices with repeated eigenvalues and nondiagonalizable matrices in $\cM_n(\Z;H)$, respectively. 

We recall that from~\cite[Theorem 1.1]{OS}, \begin{equation}\label{eqn:OS}
H^{(n^2+n-2)/2} \ll N_n(H) \le R_n(H) \ll H^{n^2-\Delta_n}\log H,
\end{equation} with
\[
\Delta_n \coloneqq \max_{1\le r\le \lfloor n/2\rfloor} \min \left(n-\dfrac{r(r+1)}{2},r+1 \right)  \text{ for }n\ge 11.
\]
For $3 \le n \le 10$, one may take $\Delta_3=\Delta_4=2$,  $\Delta_6=\Delta_9=3$, $\Delta_5=\Delta_7=\Delta_{10} =4$ and $\Delta_8=5$. Note that, as $n \to \infty$, $\Delta_n/\sqrt{2n}\to 1$. 

In addition, for $n=2$, they proved \begin{equation*}
H^2 \le R_2(H) \le H^{2+o(1)},
\end{equation*} with the $\log H$ term being replaced with $H^{o(1)}$.  We improve this bound in our main result by providing the following asymptotic formula for $N_2(H)$ and $R_2(H)$.

\begin{theorem}\label{thm:2x2}
    As $H\to \infty$, we have \begin{equation*}
        N_2(H)=R_2(H)=\dfrac{36}{\pi^2} H^2\log H + \omega_0 H^2+O(H^{5/3} (\log H)^{2/3}),
    \end{equation*} for an explicit constant $\omega_0$ defined in~\eqref{eqn:omega0}.
\end{theorem}
Our key argument to prove Theorem~\ref{thm:2x2} is based on counting solutions to a certain Diophantine equation over an asymmetric box, to which we now define. For parameters $K,H>0$, let $M(K,H)$ be the number of integer tuples $(p,q,r)$ with $0<p\le K$, $0<q,r\le H$ satisfying \begin{equation}\label{eqn:pqrintro}
p^2=qr.
\end{equation}

Note that the case $H=K$  corresponds to the problem of counting pairs of integers $(q,r)$ with $0<q,r\le H$ such that $qr$ is a square, for which an asymptotic formula is already known in~\cite{Tol} and further generalised in~\cite{Afif4,dlBKS}. However, we will provide a more explicit asymptotic of this quantity in our result, recovering a result first stated by Elkies~\cite{Elk} in MathOverflow.

Returning to~\eqref{eqn:pqrintro}, we may assume $K \le H$, since $M(K,H) = M(H,H)$ when $H < K$. Furthermore, we may assume $K \ge \sqrt{H}$, because when $K < \sqrt{H}$, we immediately obtain$$M(K,H) = M(K,K^2) = \sum_{k \le K} \tau(k^2),$$as every divisor of $k^2$ in this case lies between $1$ and $K^2<H$.

We are now ready to state our result, where we obtain the following uniform asymptotic formula for $M(K,H)$ in this interval, and an improved formula with a second term when $K=H-\alpha$, for a constant $\alpha>0$.
\begin{theorem}\label{thm:MKH}
Let $ \sqrt H \le K\le H$.  As $H,K\to \infty$, we have \[M(K,H)= \dfrac{6K}{\pi^2} \log H\left(1-\log \dfrac{K}{H} \right) + O\left( H\right).\]

  In addition, if $K=H-\alpha$ for a fixed constant $\alpha\ge 0$, we have \begin{equation}\label{eqn:H-alpha}
  M(H-\alpha,H) = 
 \dfrac{6}{\pi^2} H\log H + \omega  H +O(  H^{2/3}),
  \end{equation} with $\omega$ being an explicit constant defined in~\eqref{eqn:omega}.
\end{theorem}
By setting $\alpha=0$ in~\eqref{eqn:H-alpha}, we obtain an improvement of~\cite{Afif4,dlBKS,Tol} in the uniform setup previously mentioned.

As a corollary of Theorem~\ref{thm:MKH}, we also obtain an asymptotic formula for $C_2(H;(x-\alpha)^2)$, with the number of $2\times 2$ matrices with given characteristic polynomial $(x-\alpha)^2$. Note that~\cite{G2} previously proved a similar result, but with a weighed counting; in particular their method would not work in the current case of uniform counting. 

Otherwise, no such asymptotical result are previously known for the number of matrices with given characteristic polynomial except for probably the case $f=x^2$; even for the $2\times 2$ case, the best known uniform results can be inferred from Habegger--Ostafe--Shparlinski~\cite{HOS}, who stated matching lower and upper bounds up to an error term $H^{o(1)}$, followed by Habegger\cite[Theorem 6]{Hab}, who provided $O(H\log H \log\log H)$ as an uniform upper bound, and $O(H\log H)$ as an upper bound for a fixed polynomial $f$.

\begin{corollary}\label{cor:givchar}
 Let $\alpha \in \Z$ be fixed. Then, as $H\to \infty$, we have \begin{equation}\label{eqn:givchar}
       C_2(H;(x-\alpha)^2)=\dfrac{24}{\pi^2} H\log H + \omega_1 H +O(  H^{2/3} ),
    \end{equation} with $\omega_1$ defined in~\eqref{eqn:omega1}.
\end{corollary}
This result implies that the matrices in the set of nondiagonalisable $2\times 2$ matrices are asymptotically equally distributed with respect to their characteristic polynomials, when the polynomials are fixed. In addition, if we let $\alpha=0$, we also obtain that the number of nilpotent matrices in $\cM_2(\Z;H)$ is asymptotically~\eqref{eqn:givchar}, as $H\to \infty$. We may compare this with~\cite[Theorem 2.6]{Afif2} for a result of similar flavour but the entries are replaced with Egyptian fractions; in fact, the exact same asymptotic should hold in this case.

While this paper was in preparation, Luo--Song--Zeng~\cite[Proposition 7.3]{LSZ} gave an asymptotic formula for $C_2(H;x^2)$ of strength comparable to Corollary~\ref{cor:givchar}. However, we note that in this case, the asymptotic can be derived from Elkies's answer mentioned earlier in~\cite{Elk}.

Returning to the problem for general $n\times n$ matrices, we obtain the following improvement of~\eqref{eqn:OS} by providing an explicit construction. 

\begin{theorem}\label{thm:lowerbound}
    As $H\to \infty$, we have $N_n(H)\gg H^{n^2-2n+2}\log H$.
\end{theorem}
Note that for $n=2$, this bound matches the formula found in Theorem~\ref{thm:2x2}.

\subsection{Other results}We discuss three results related to those in the previous sections, each of independent interest.

The first result, related to Corollary~\ref{cor:givchar}, considers the statistics of $\SL_n(\Z)$, the set of $n\times n$ integer matrices of determinant $1$. There have been previous interests in the statistics of this set, as seen in~\cite{BS,K,Kri,New}.
In the spirit of~\cite[Section 1.3]{OS}, which proposed the problem of counting matrices in $\SL_n(\Z)$ of given discriminant, we also consider the problem of counting nondiagonalizable matrices in $\SL_n(\Z)$ of bounded height $H$. Let $R^{\SL}_n(H)$ be the number of such matrices. 
From~\cite[Example 1.7]{GN} and~\cite[Equation (1.3)]{OS}, we obtain \[
R^{\SL}_n(H) \ll H^{n^2-n- [4\lceil (n-1)/2\rceil (n^2+n)]^{-1}}.
\]In particular, similar to the case of $\cM_n(\Z)$, we note that almost all matrices in $\SL_n(\Z)$ are diagonalizable with this perspective, as seen by~\cite{K}.

We obtain the following improvement for the case $n=2,3$.
\begin{corollary}
As $H\to \infty$, we have \begin{align*}
   R^{\SL}_2(H) = \dfrac{48}{\pi^2} H\log H + 2\omega_1 H +O(  H^{2/3} ), \qquad   R^{\SL}_3(H) = O(H^3 (\log H)^6),
    \end{align*} with $\omega_1$ defined in~\eqref{eqn:omega1}.
\end{corollary}
\begin{proof}
For the case $n=2$, we note that the only possible characteristic polynomial of a nondiagonalizable $2\times 2$ integer matrix $A\in \SL_2(\Z)$ is $(x-1)^2$ and $(x+1)^2$. The proof is complete by applying Corollary~\ref{cor:givchar} to each of these polynomials.

For $n=3$, the only possible characteristic polynomials are $(x-1)^3$ and $(x+1)^2(x-1)$. From Habegger~\cite[Theorem 1]{Hab}, the number of $3\times 3$ matrices in $\cM_3(\Z;H)$ with given characteristic polynomial $f$ is at most $O(H^3(\log H)^6)$. We apply these to complete the proof. 
\end{proof}

The first result, as a corollary of Theorem~\ref{thm:2x2}, is related to the statistics of the restricted divisor function $\tau_H$, defined as \begin{equation}\label{eqn:restdiv}
    \tau_H(n)=\#\{(a,b)\in \Z^2 \colon n=ab, 1\le a,b\le H\}.
\end{equation} This function naturally appears in various problems, as the problem of classifying maximal-size product sets of random subsets of $\Z$ (e.g.\:\cite{M,M2}), determining the irrational numbers $\alpha$ for which the pair correlation for the fractional parts of $n^2\alpha$ is Poissonian (e.g.\:\cite{Truelsen,Shpa12I}), and arithmetic statistics of integer matrices (as seen in~\cite{Afif3,Afif4}).  
Several statistics related to this function are known, as seen in~\cite{Afif3,Afif4,MS}; see~\cite[Section 1.1]{Afif6} for further discussions.

In this line, we obtain some results related to the statistics of $\tau_H$.

\begin{corollary}\label{cor:p}
Let $\alpha>0$ be a fixed integer. Then, as $H,K\to \infty$ (with $\sqrt H \le K \le H$), we have \begin{align*}
  &   \sum_{1\le n\le K} \tau_H(n^2)= \dfrac{6K}{\pi^2} \log H\left(1-\log \dfrac{K}{H} \right) + O\left( H\right),\\
 & \sum_{1\le n\le H-\alpha} \tau_H(n^2)=
 \dfrac{6}{\pi^2} H\log H + \omega  H +O(  H^{2/3}),
 \\&    \sum_{1\le n\le H} n\tau_H(n^2) = \dfrac{3}{2\pi^2} H^2 \log H + \eta H^2 + O(H^{5/3}(\log H)^{2/3}),
    \end{align*}with $\eta$ defined in Proposition~\ref{prp:kxv} and $\omega$ defined in~\eqref{eqn:omega}.
\end{corollary}

\begin{proof}
The first two equations follow immediately from Theorem~\ref{thm:MKH} by noting $M(K,H)=\sum_{1\le n\le K}\tau_H(n^2)$. The third equation is proven at Section~\ref{sec:2x2}, in particular in~\eqref{eqn:Mqr2} and~\eqref{eqn:kxy3}.
\end{proof}
We may compare these results with similar expressions where the function $\tau_H$ is replaced with the usual divisor function $\tau$. In this case, Kampamolla--Ayyadurai~\cite{KA} proved, under a strong version of Riemann Hypothesis, that as $H\to \infty$,\[
\sum_{n\le H} \tau(n^2)=A_1H(\log H)^2+A_2H\log H+A_3H+O(H^{1/3+\varepsilon}),
\] for all $\varepsilon>0$ and some real constants $A_1$, $A_2$, $A_3$. Without Riemann Hypothesis, we only have $O(H^{1/2}\exp(-C(\log H)^{3/5}(\log \log H)^{-1/5})$, as cited at~\cite[Equation 1.6]{KA} from~\cite{Ivic}.

In addition, we also consider a related problem to Corollary~\ref{cor:givchar}, where instead of considering $2\times 2$ matrices with $\alpha$ as an eigenvalue of multiplicity $2$, we consider such matrices with eigenvalue $\alpha$. We obtain the following asymptotic on  $P_2(H;\alpha)$, the number of $2\times 2$ matrices in $\cM_2(\Z;H)$ with eigenvalue $\alpha$, when $\alpha$ is an integer.

\begin{theorem}\label{thm:fixedalpha}
    Let $\alpha\in \Z$. Then, for every $\varepsilon>0$, as $H\to \infty$, 
    \[P_2(H;\alpha) = \dfrac{96}{\pi^2} H^2\log H + CH^2+O(H^{547/416+\varepsilon}),
    \] with $C$ defined in Lemma~\ref{lem:ACZ}.
\end{theorem}
Note that for $\alpha=0$, we recover the asymptotic formula for the number of singular matrices in $\cM_2(\Z;H)$. Such formula was first stated at~\cite{Afif3,Afif4}, however these are easy corollaries on the related counting results in~\cite{ACZ,LiuZhai, Merc,ShiS}. Further discussion on the formula is available in Lemma~\ref{lem:ACZ}.

\begin{proof}
We first prove the bounds
\begin{equation}\label{eqn:squeeze}P_2(H-|\alpha|;0) \le P_2(H;\alpha) \le P_2(H+|\alpha|;0).\end{equation}
that holds for all $H>|\alpha|$ and fixed $\alpha\in \Z$. Without loss of generality, let $\alpha>0$.

    First, let $B\in \cM_2(\Z)$ and $A=\alpha I_2+B$. Since
    \begin{equation}\label{eqn:AB}\det(\lambda I_2-A)=\det((\lambda -\alpha )I_2-B),\end{equation}
    then $0$ is eigenvalue of $B$  if and only if $\alpha$ is eigenvalue of $A$.

    First, note that if $B\in \cM_2(\Z;H-\alpha)$, then $A\in \cM_2(\Z;H)$. Thus,~\eqref{eqn:AB} defines an injective map from matrices $B \in \cM_2(\Z;H-\alpha)$ with eigenvalue $0$ to matrices $A\in \cM_2(\Z;H)$ with eigenvalue $\alpha$. This easily implies the lower bound of~\eqref{eqn:squeeze}.

    To prove the upper bound of~\eqref{eqn:squeeze}, we repeat a similar argument with considering the matrices $A\in \cM_2(\Z;H)$ and $B\in \cM_2(\Z;H+\alpha)$. This completes our proof of~\eqref{eqn:squeeze}.

    Henceforth, after obtaining~\eqref{eqn:squeeze}, we apply Lemma~\ref{lem:ACZ} to each bound of~\eqref{eqn:squeeze} and take $H\to \infty$ to complete the proof of Theorem~\ref{thm:fixedalpha}.
\end{proof}

\subsection{Notations and conventions}

We use both Landau and Vinogradov notations to describe the order of an expression. For $U$ and $V$ tending to infinity with respect to some variable(s) $x$, the equivalent notations
\[
U = O(V) \quad \Longleftrightarrow \quad U \ll V \quad \Longleftrightarrow \quad V\gg U
\] 
 mean that $|U|\le c V$ for some positive constant $c$ which may depend on the dimension variables (usually $m$ and $n$), which are fixed.  Note that when $x$ represents some independent variables, we usually consider all variables tending to infinity, unless stated otherwise. Also, we sometimes put subscripts under the notation to denote dependencies.
 
 We also use the following related notations: \begin{itemize}
    \item $U=o(V)$ if and only if $\lim\limits_{U,V\to \infty} U/V \to 0$,
    \item $U\sim V$  if and only if $\lim\limits_{U,V\to \infty} U/V \to 1$,
    \item $U \asymp V$  if and only if $U\ll V$ and $V\ll U$.
\end{itemize}We also write $X^{o(1)}$ for an expression in $X$ whose exponent tends to 0 as $X \to \infty$. The final clause is sometimes omitted when the variables tending to infinity are clear from context.

We denote $\varphi(n)$, $\tau(n)$ as the number of relatively prime integers not exceeding $n$ and the number of divisors of $n$, respectively.
The notation $\zeta(n)$ denote the Riemann zeta function evaluated at $n$.

\section{Preliminary results}
To prove Theorem~\ref{thm:MKH}, we first collect the following classical estimations of several summation results, as seen at~\cite[Chapter 3, Exercise 3 and 6-8; Chapter 11]{Apo}
\begin{lemma}\label{lem:est}
    As $X\to \infty$, we have \begin{align*}
    &\sum_{1\le m\le X } m^2\varphi(m) = \dfrac{3}{2\pi^2} X^4 + O(X^3\log X),\\
    &\sum_{1\le m\le X } \varphi(m) = \dfrac{3}{\pi^2} X^2 + O(X\log X),\\
    &\sum_{1\le m\le X} \dfrac{\varphi(m)}{m^2} = \dfrac{6}{\pi^2} \log X+\kappa +O\left(\dfrac{\log X}{X}\right),\\
    &  \sum_{1\le m\le X} \dfrac{\tau(m)}{m^2} = \dfrac{\pi^4}{36} +O\left(\dfrac{\log X}{X}\right),\\
    &\sum_{1\le m\le X} \dfrac{\mu(m)}{m^2} = \dfrac{6}{\pi^2} +O\left(\dfrac{1}{X}\right),\\
    &\sum_{1\le m\le X} \dfrac{\mu(m)\log m}{m^2} = \dfrac{\zeta'(2)}{\zeta(2)^2} +O\left(\dfrac{\log X}{X}\right).
    \end{align*}
    with $\kappa = \dfrac{6}{\pi^2} \left(\gamma-\dfrac{\zeta'(2)}{\zeta(2)}\right)$.
\end{lemma}
We also use the following approximation for $f(x)=1/x$, obtained by applying the Euler-Maclaurin expansion to $f$.
\begin{lemma}\label{lem:1/x}
    As $X \to \infty$, we have \[
    \sum_{1\le x\le X} \dfrac{1}{x} = \log X + \gamma + O\left(\dfrac{1}{X} \right),
    \] where $\gamma$ is the Euler-Mascheroni constant.
\end{lemma}

We also recall a well-known result on the number of integers in an interval that are relatively prime, see~\cite[Lemma 2.7]{Afif3}
\begin{lemma}\label{lem:relprim}
    As $X,Y \to \infty$, we have \[
    \sum_{\substack{0<x\le X\\\gcd(x,Y)=1}} 1 =  \dfrac{X}{Y}\varphi(Y) +O(\tau(Y)).
    \]
\end{lemma}

We also need to derive the following two summations over integers of the form $kx^2\le X$, where $k$ and $x$ are positive integers.
\begin{proposition}\label{prp:kx}
    \begin{equation*}
         \sum_{\substack{kx^2\le X\\1\le k\le X\\ 1\le x\le \sqrt X}} x = \dfrac{1}{2} X\log X + \left(\dfrac{3}{2}\gamma-\dfrac{1}{2}\right) X + O (X^{2/3}).
    \end{equation*}
\end{proposition}

\begin{proof}
    Split the summation according to a parameter $R$, to be determined later. In particular, by applying the inclusion-exclusion principle, we obtain \begin{align}\label{eqn:XR}
          \sum_{\substack{kx^2\le X\\1\le k\le X\\ 1\le x\le \sqrt X}} x = \sum_{1\le x\le R} x \sum_{k \le X/x^2} 1 + \sum_{1\le k \le X/R^2} \sum_{1\le x\le \sqrt{X/k}}x - \sum_{\substack{1\le x\le R\\ 1\le k\le X/R^2}} x
    \end{align}
We deal with these three summations separately, using the identities from Lemma~\ref{lem:est}.  For the first summation of~\eqref{eqn:XR}, we have \begin{align*}
    \sum_{1\le x\le R} x \sum_{k \le X/x^2} 1 = \sum_{1\le x\le R} \left[ \dfrac{X}{x} +O(x)  \right] = X\log R + \gamma X + O \left(\dfrac{X}{R}+R^2\right).
\end{align*}For the second summation of~\eqref{eqn:XR}, we have \begin{align*}
   \sum_{1\le k \le X/R^2} \sum_{1\le x\le \sqrt{X/k}}x= \sum_{1\le k \le X/R^2} \left[\dfrac{1}{2}\dfrac{X}{k} +O \left(\sqrt{\dfrac{X}{k}}\right)  \right]
= \dfrac{1}{2} X \log \dfrac{X}{R^2} + \dfrac{\gamma}{2}X + O \left(R^2+\dfrac{X}{R}\right).
\end{align*}
For the last summation of~\eqref{eqn:XR}, we have
\begin{align*}
   \sum_{\substack{1\le x\le R\\ 1\le k\le X/R^2}} x = \sum_{1\le k \le X/R^2} (\dfrac{1}{2}R^2+O(R)) =   \dfrac{1}{2}X + O \left(R^2+\dfrac{X}{R}\right).
\end{align*}

Substituting these equations to~\eqref{eqn:XR} we obtain
\begin{align*}
          \sum_{kx^2\le X} x = \dfrac{1}{2} X\log X + \left(\dfrac{3}{2}\gamma-\dfrac{1}{2}\right) X + O \left(R^2+\dfrac{X}{R}\right).
\end{align*}
The proof is completed by setting $R=X^{1/3}$.
\end{proof}

\begin{proposition}\label{prp:kxv}
    \begin{equation*}
         \sum_{\substack{kx^2\le X\\1\le k\le X\\ 1\le x\le \sqrt X}} kx^2\varphi(x) = \dfrac{3}{2\pi^2} X^2 \log X + \eta X^2 + O(X^{5/3}(\log X)^{2/3}),
    \end{equation*} with $\eta= \dfrac{\kappa}{2}+\dfrac{3}{2\pi^2}\gamma-\dfrac{3}{4\pi^2}$ and $\kappa$ defined in Lemma~\ref{lem:est}.
\end{proposition}

\begin{proof}
    Again, we split the summation according to a parameter $R$, to be determined later. In particular, by applying the inclusion-exclusion principle, we obtain \begin{align}\label{eqn:kx}
        \sum_{\substack{kx^2\le X\\1\le k\le X\\ 1\le x\le \sqrt X}} kx^2\varphi(x) = \sum_{1\le x\le R} x^2\varphi(x) \sum_{k \le X/x^2} k + \sum_{1\le k \le X/R^2}k \sum_{1\le x\le \sqrt{X/k}}x^2\varphi(x) - \sum_{\substack{1\le x\le R\\ 1\le k\le X/R^2}} kx^2\varphi(x).
    \end{align}We deal with these three summations separately, using the identities from Lemma~\ref{lem:est}. For the first summation of~\eqref{eqn:kx}, we have \begin{align*}\begin{split}
   \sum_{1\le x\le R} x^2\varphi(x) \sum_{k \le X/x^2} k &= \dfrac{1}{2} \sum_{1\le x\le R} x^2\varphi(x) \left(\dfrac{X^2}{x^4}+O\left(\dfrac{X}{x^2}\right)\right) \\&= \dfrac{3}{\pi^2}X^2\log R + \dfrac{\kappa}{2} X^2+ O\left(\dfrac{X^2\log R}{R} +XR^2\right).\end{split}
\end{align*}For the second summation of~\eqref{eqn:kx}, we have \begin{align*}\begin{split}
\sum_{1\le k \le X/R^2}k \sum_{1\le x\le \sqrt{X/k}}x^2\varphi(x) &= \sum_{1\le k\le X/R^2} k\left[ \dfrac{3}{2\pi^2} \dfrac{X^2}{k^2} + O\left(\dfrac{X^{3/2}}{k^{3/2}}\log \dfrac{X}{k} \right) \right]
\\&= \dfrac{3}{2\pi^2} X^2 \left(\log \dfrac{X}{R^2}+\gamma + O\left(\dfrac{R^2}{X}\right) \right) + O\left( X^{3/2} \dfrac{X^{1/2}}{R} \log X  \right)
\\&= \dfrac{3}{2\pi^2} X^2 \left(\log \dfrac{X}{R^2}+\gamma \right) + O\left( R^2X+\dfrac{X^2\log X}{R}  \right)\end{split}
\end{align*}
For the last summation of~\eqref{eqn:kx}, we have
\begin{align*}\begin{split}
   \sum_{\substack{1\le x\le R\\ 1\le k\le X/R^2}} kx^2\varphi(x) &=  \sum_{\substack{1\le x\le R}} \dfrac{1}{2}x^2\varphi(x) \left[\dfrac{X^2}{R^4}+O\left(\dfrac{X}{R^2}\right)\right] \\&=   \left(\dfrac{3}{4\pi^2}R^4+O(R^3\log R)\right) \left[\dfrac{X^2}{R^4}+O\left(\dfrac{X}{R^2}\right)\right] 
   \\&= \dfrac{3}{4\pi^2} X^2 + O\left( \dfrac{X^2\log R}{R} +XR^2 \right).
   \end{split}
\end{align*}

Substituting these equations to~\eqref{eqn:kx}, we obtain \begin{equation*}
        \sum_{kx^2\le X} kx^2\varphi(x) =\dfrac{3}{\pi^2}X^2\log R + \dfrac{\kappa}{2} X^2 +\dfrac{3}{2\pi^2} X^2 \left(\log \dfrac{X}{R^2}+\gamma \right)-\dfrac{3}{4\pi^2} X^2 + O\left( \dfrac{X^2\log X}{R} +XR^2 \right).
\end{equation*}
By letting $R=X^{1/3}(\log X)^{1/3}$, we obtain
\begin{align*}
     \sum_{kx^2\le X} kx^2\varphi(x) &= \dfrac{\kappa}{2} X^2 +\dfrac{3}{2\pi^2} X^2 \left(\log X+\gamma \right)-\dfrac{3}{4\pi^2} X^2 + O\left(X^{5/3} (\log X)^{2/3}  \right)
    \\ &= \dfrac{3}{2\pi^2} X^2 \log X + \eta X^2 + O(X^{5/3}(\log X)^{2/3}),
\end{align*}
with $\eta= \dfrac{\kappa}{2}+\dfrac{3}{2\pi^2}\gamma-\dfrac{3}{4\pi^2}$, which completes our proof.
\end{proof}

Finally, to prove Theorem~\ref{thm:fixedalpha}, we recall the following asymptotic for $P_2(H;0)$, the number of $2\times 2$ singular matrices in $\cM_2(\Z;H)$ from~\cite[Equation (1.3)]{Afif3} and~\cite{Afif4}. However, here we replace the error term, which was based from Ayyad--Cochrane--Zheng~\cite{ACZ}, with the improved version from  Shi~\cite[Theorem 1]{ShiS}, see also Liu--Zhai~\cite{LiuZhai}.

\begin{lemma}\label{lem:ACZ}
    As $H\to \infty$, we have that, for all $\varepsilon>0$, 
    \[
    P_2(H;0) = \dfrac{96}{\pi^2} H^2\log H + CH^2+O(H^{547/416+\varepsilon}),
    \] with $C= \dfrac{48}{\pi^2}\left(4\gamma-\dfrac{12\,\zeta'(2)}{\pi^2}-1\right)$.
\end{lemma}

\section{Proof of Theorem~\ref{thm:MKH}}We first prove the first statement, for independent variables $H$ and $K$. 
We may rewrite $q=kx^2$, $r=ky^2$ with $\gcd(x,y)=1$. With this parametrisation, we now instead count the number of positive integer tuples $(k,x,y)$ with $\gcd(x,y)=1$ and \begin{equation}\label{eqn:kxy}
kx^2,ky^2\le H, \quad kxy\le K, 
\end{equation} equivalent to \[
k \le \min \left ( \left \lfloor  \dfrac{H}{\max(x,y)^2} \right\rfloor,\left \lfloor  \dfrac{K}{xy} \right\rfloor \right)  .
\]

We then have \begin{equation}\label{eqn:MKH-initial}
    M(K,H) = \sum_{\substack{1\le x,y\le \lfloor \sqrt{H}\rfloor \\\gcd(x,y)=1}}\min\left ( \left \lfloor  \dfrac{H}{\max(x,y)^2} \right\rfloor,\left \lfloor  \dfrac{K}{xy} \right\rfloor \right) .
\end{equation}

Summing with respect to $m=\max(x,y)$, we first note that when $m=1$, the expression is equal to $\lfloor K\rfloor$. Then, when $m>1$, we sum the expression over $(x,y)=(m,i)$ or $(i,m)$, with $\gcd(i,m)=1$ and $1\le i<m$. Hence, we may rewrite~\eqref{eqn:MKH-initial} as 
\begin{align}\begin{split}\label{eqn:NH-alpha}
     M(K,H) &= K + O(1)+2\sum_{2\le m\le \lfloor \sqrt{H} \rfloor} \sum_{\substack{1\le i\le m\\ \gcd(i,m)=1}} \min \left( \left\lfloor  \dfrac{H}{m^2} \right\rfloor , \left \lfloor\dfrac{K}{mi} \right \rfloor  \right)
\end{split}\end{align}
We now split the summation in~\eqref{eqn:NH-alpha}. By noting that \[
\dfrac{H}{m^2} \le \dfrac{K}{mi} \iff i\le  \dfrac{Km}{H},
\] and letting $\dfrac{Km}{H}=n_m$, we obtain
\begin{equation}\label{eqn:nm} \sum_{2\le m\le \lfloor \sqrt{H} \rfloor} \sum_{\substack{1\le i\le m\\ \gcd(i,m)=1}}  \min \left( \left\lfloor  \dfrac{H}{m^2} \right\rfloor , \left \lfloor\dfrac{K}{mi} \right \rfloor  \right) = \sum_{2\le m\le \lfloor \sqrt{H} \rfloor} \sum_{\substack{1\le i\le n_m\\ \gcd(i,m)=1}} \left\lfloor  \dfrac{H}{m^2} \right\rfloor + 
\sum_{2\le m\le \lfloor \sqrt{H} \rfloor} \sum_{\substack{n_m<i\le m \\ \gcd(i,m)=1}} \left \lfloor\dfrac{K}{mi} \right \rfloor .
\end{equation}
We first estimate the second summation of~\eqref{eqn:nm}. By applying Möbius inversion formula and Lemma~\ref{lem:1/x}, we obtain \begin{align*}
    \sum_{\substack{n_m<i\le m \\ \gcd(i,m)=1}}\dfrac{K}{mi} &= \dfrac{K}{m} \sum_{d|m} \frac{\mu(d)}{d} \sum_{n_m/d <i<m/d} \dfrac{1}{i}
    \\&= \dfrac{K}{m} \sum_{d|m} \dfrac{\mu(d)}{d}\left[\log \dfrac{m}{n_m} +   O \left( \dfrac{d}{m}+\dfrac{d}{n_m}   \right)     \right]
    \\&= \dfrac{K\varphi(m)}{m^2}  \log \dfrac{H}{K} + O\left(\dfrac{H\tau(m)}{m^2}\right)  ,
\end{align*} where the last line are obtained by applying properties of the Möbius function. 
Combining this result and applying Lemma~\ref{lem:relprim} to the first summation of~\eqref{eqn:nm}, we obtain
\begin{align*} \sum_{\substack{1\le i\le m\\ \gcd(i,m)=1}}  \left[ \min \left ( \dfrac{H}{m^2} ,\dfrac{K}{mi} \right)  \right] &= \sum_{\substack{1\le i\le n_m\\ \gcd(i,m)=1}} \dfrac{H}{m^2} + 
\sum_{\substack{n_m<i\le m \\ \gcd(i,m)=1}}\dfrac{K}{mi}\\
&= \dfrac{H}{m^2} \cdot   \dfrac{\varphi(m)n_m}{m} + O\left(\dfrac{H}{m^2}\tau(m)\right)+ \dfrac{K\varphi(m)}{m^2}  \log \dfrac{H}{K} + O\left(\dfrac{H\tau(m)}{m^2}\right) \\
&= \dfrac{K\varphi(m)}{m^2}\left(1-\log \dfrac{K}{H} \right) + O \left( \dfrac{H\tau(m)}{m^2}  \right).
\end{align*}

Substituting this to~\eqref{eqn:MKH-initial} and applying Lemma~\ref{lem:est}, we have \begin{align*}
M(K,H)&= 2\sum_{2\le m\le \lfloor \sqrt{H}\rfloor} \left[ \dfrac{K\varphi(m)}{m^2} \left(1-\log \dfrac{K}{H} \right)  + O \left( \dfrac{H\tau(m)}{m^2}  \right)\right] + O(H)
\\&= \dfrac{6K}{\pi^2} \log H\left(1-\log \dfrac{K}{H} \right)  + O\left( H\right),
\end{align*}
which completes the proof of the first part of Theorem~\ref{thm:MKH}.

Continuing to the case $K=H-\alpha$, we first observe that when $H> \alpha^2$, $n_m = Km/H > m-1$ for all $2\le m\le \sqrt H$. Thus, the second summation in~\eqref{eqn:nm} is empty, and we may instead write 
\begin{align}\begin{split}\label{eqn:nmsmall}
    \sum_{2\le m\le \lfloor \sqrt{H} \rfloor} \sum_{\substack{1\le i\le m\\ \gcd(i,m)=1}}  \min \left( \left\lfloor  \dfrac{H}{m^2} \right\rfloor , \left \lfloor\dfrac{H-\alpha}{mi} \right \rfloor  \right) &= \sum_{2\le m\le \lfloor \sqrt{H} \rfloor} \sum_{\substack{1\le i\le m\\ \gcd(i,m)=1}} \left\lfloor  \dfrac{H}{m^2} \right\rfloor 
    \\ & = -H+ \sum_{1\le m\le \sqrt H }\varphi(m) \left\lfloor  \dfrac{H}{m^2} \right\rfloor +O(1).
    \end{split}
\end{align}

We then have, by applying hyperbola methods and Mobius identities, 
\begin{align}\label{eqn:splitM}
    \begin{split}
         \sum_{1\le m\le \sqrt H }\varphi(m) \left\lfloor  \dfrac{H}{m^2} \right\rfloor &= \sum_{1\le m\le \sqrt{H}} \sum_{1\le k \le H/m^2} \varphi(m)
         \\ &= \sum_{1\le km^2\le H} \varphi(m)
         \\ & = \sum_{k{m_1^2m_2^2\le H}}\sum_{m=m_1m_2}  \mu(m_1)m_2
         \\&= \sum_{1\le m_1\le \sqrt H} \mu(m_1) \sum_{km_2^2\le H/m_1^2} m_2
         \end{split}
         \end{align}

Applying Proposition~\ref{prp:kx}, we then have
\begin{align}\label{eqn:expanded}
    \begin{split}
     \sum_{1\le m\le \sqrt H }\varphi(m) \left\lfloor  \dfrac{H}{m^2} \right\rfloor &= \sum_{1\le m_1\le \sqrt H} \mu(m_1) \left[
        \dfrac{1}{2} \dfrac{H}{m_1^2}  \log \dfrac{H}{m_1^2}  + \left(\dfrac{3}{2}\gamma-\frac{1}{2}\right) \dfrac{H}{m_1^2}  + O \left(\dfrac{H^{2/3}}{m_1^{4/3}}  \right) \right]
        \\&= \left[\dfrac{1}{2} H \log H + \left(\dfrac{3}{2}\gamma-\dfrac{1}{2}\right)H\right] \sum_{1\le m_1\le \sqrt H}  \dfrac{\mu(m_1)}{m_1^2} \\& \qquad - H \sum_{1\le m_1\le \sqrt H}  \dfrac{\mu(m_1)\log m_1}{m_1^2} +O(H^{2/3})
        \\& = \dfrac{3}{\pi^2} H\log H + \dfrac{1}{\zeta(2)} \left(\dfrac{3}{2}\gamma -\dfrac{1}{2}\right) H -\dfrac{\zeta'(2)}{\zeta(2)^2} H + O(H^{2/3}).
    \end{split}
\end{align}

Substituting this equation to~\eqref{eqn:nmsmall} and~\eqref{eqn:NH-alpha} and setting \begin{equation}\label{eqn:omega}
\omega = 1 + 2 \left ( -1 +\dfrac{1}{\zeta(2)} \left(\dfrac{3}{2}\gamma -\dfrac{1}{2}\right)  -\dfrac{\zeta'(2)}{\zeta(2)^2}  \right) = \dfrac{1}{\zeta(2)} \left( 3\gamma-1 - \dfrac{2\zeta'(2)}{\zeta(2)}  \right) -1
\end{equation}
completes the proof of Theorem~\ref{thm:MKH}.

\section{Proof of Theorem~\ref{thm:2x2}, Corollaries \ref{cor:givchar} and \ref{cor:p}}\label{sec:2x2}
In this section, we aim to find asymptotics for $N_2(H)$ and $R_2(H)$. We first note that the only diagonalizable $2\times 2$ integer matrices with repeated eigenvalues are $\alpha I_2$. Hence, we have $R_2(H)=N_2(H)+2H+1$, and thus we may only consider the problem of counting $N_2(H)$. Note that without loss of generality, we may let $H$ be a positive integer.

Next, any nondiagonalizable matrix $A\in \cM_2(\Z)$ must satisfy the following conditions: \begin{itemize}
    \item $A$ has a repeated eigenvalue $\alpha$, which must be an integer. In other words, the characteristic polynomial of $A$ must be $(x-\alpha)^2$, with $A\ne \alpha I_2$
    \item $\rank(\alpha I_2-A)=1$.
\end{itemize}
Hence, we have \begin{equation}\label{eqn:decomposA}
A= \alpha I_2 + \begin{pmatrix}
    p&q\\r&s
\end{pmatrix}= \begin{pmatrix}
    p+\alpha &q \\ r&s+\alpha
\end{pmatrix},
\end{equation} with $p$, $q$, $r$, $s$ are integers with $ps=qr$. Furthermore, since $\alpha$ is a repeated eigenvalue, we have $p+\alpha+s+\alpha=2\alpha \iff p=-s$. In addition, we also have $(p,q,r)\ne (0,0,0)$.

Hence, counting $N_2(H)$ is equivalent to counting the number of integer tuples $(p,q,r,\alpha)$ with \begin{equation}\label{eqn:-p^2qr}
-p^2=qr
\end{equation} and $ p+\alpha,-p+\alpha,q,r\in [-H,H]$. Note that this imply both $p\in [-H+\alpha,H-\alpha]$ and $p\in [-H-\alpha,H+\alpha]$. Adding these bounds, we obtain $\alpha \in [-H,H]$. Also, note that due to symmetry, for any $\beta$, the number of tuples $(p,q,r,\alpha)$ with $\alpha=\beta$ is equal to the number of tuples $(p,q,r,\alpha)$ with $\alpha=-\beta$. Hence, we may now assume $\alpha\ge 0$.

In order to relate our counting to Theorem~\ref{thm:MKH}, we first exclude solutions to~\eqref{eqn:-p^2qr} where one of the variables are equal to zero. Note that $p=0$ and exactly one of $q$ and $r$ is equal to $0$. Since $q,r,\alpha \in [-H,H]$, we obtain $4H(2H+1)$ possible tuples $(p,q,r,\alpha)$, which corresponds to the same amount of matrices.

Hence, we may now count solutions to~\eqref{eqn:-p^2qr} such that none of $p$, $q$, $r$ are zero. We first fix $\alpha\ge 0$. By considering all possible sign choices for $p$, $q$, $r$, we note that the number of tuples satisfying~\eqref{eqn:-p^2qr} is exactly four times the number of positive integer tuples $(p,q,r)$ satisfying $p^2=qr$, with $p\le H-\alpha$ and $q,r \le H$. With this observation, we obtain \begin{equation}\label{eqn:NM}
    N_2(H)-4H(2H+1) = 4M(H),
\end{equation} where $M(H)$ is the number of integer tuples $(p,q,r,\alpha)$  with  \begin{equation}\label{eqn:pqra}|\alpha|\le H,\quad 1\le q,r\le H,\quad p^2=qr,\quad 1\le p\le H-|\alpha|.\end{equation}

We now prove the identity\begin{equation}\label{eqn:Mqr}
M(H)= \sum_{\substack{1\le q,r \le H\\qr \text{ is a square}}} (2H+1-2\sqrt{qr}).
\end{equation}

To prove the right-hand side of~\eqref{eqn:Mqr}, we 
count~\eqref{eqn:pqra} by first fixing an ordered pair $(q,r)$, with $1\le q,r\le H$. Such a pair contributes to the summation if and only if $qr$ is a square. Letting $p^2=qr$, we then have $0<p\le H$. Such $p$ must be unique.

Now, we count the number of possible $\alpha$ satisfying~\eqref{eqn:pqra}. Such $\alpha$ must satisfy the inequalities
\[-(H-p) \le \alpha \le H-p.\]
Since there are $2H+1-2p=2H+1-2\sqrt{qr}$ such possible value of $\alpha$, therefore, each pair $(q,r)$ such that $qr$ is a perfect square contributes exactly \[
2H+1-2\sqrt{qr}
\] times in the counting of~\eqref{eqn:pqra}. Summing over all possible pairs $(q,r)$ completes the proof of~\eqref{eqn:Mqr}.

We now simplify the right-hand side of~\eqref{eqn:Mqr}. First, note that  $\displaystyle \sum_{\substack{1\le q,r \le H\\qr \text{ is a square}}} 1$ is exactly $M(H,H)$ in Theorem~\ref{thm:MKH}. Therefore, we obtain
 \begin{equation}\label{eqn:Mqr1}
    \sum_{\substack{1\le q,r \le H\\qr \text{ is a square}}} (2H+1) =  \dfrac{12}{\pi^2} H^2\log H + 2\omega  H^2 +O(  H^{5/3} ),
\end{equation} with $\omega$ defined in~\eqref{eqn:omega}. On the other hand, $\displaystyle\sum_{\substack{1\le q,r \le H\\qr \text{ is a square}}} \sqrt{qr}$ is exactly the number of decompositions of a perfect square $p^2$ as $p^2=qr$, with $1\le q,r\le H$. Hence, by using the restricted divisor notation $\tau_H$ defined in~\eqref{eqn:restdiv}, we obtain \begin{equation}\label{eqn:Mqr2}
    \sum_{\substack{1\le q,r \le H\\qr \text{ is a square}}} \sqrt{qr} = \sum_{\substack{1\le q,r\le H\\qr=p^2}} p= \sum_{1\le p\le H} p\tau_H(p^2).
\end{equation}
It remains to derive an asymptotic for~\eqref{eqn:Mqr2}. By using the parametrisation in~\eqref{eqn:kxy}, we obtain
\begin{align}\begin{split}\label{eqn:kxy2}
    \sum_{\substack{1\le q,r\le H\\qr=p^2}} p &= \sum_{\substack{1\le kx^2,ky^2\le H\\\gcd(x,y)=1}} kxy \\& = \sum_{\substack{1\le x,y \le \sqrt H\\\gcd(x,y)=1}} xy \sum_{1\le k \le H/\max(x,y)^2} k.
    \\& 
\end{split}\end{align}
As in the proof of Theorem~\ref{thm:MKH}, we split the summation in~\eqref{eqn:kxy2} with respect to $\max(x,y)=m$. Separating the case $m=1$ and the symmetrical case $m\ge 2$, we obtain 

\begin{align}\begin{split}\label{eqn:kxy3}
    \sum_{\substack{1\le q,r\le H\\qr=p^2}} p &= \sum_{1\le k\le H} k + 2 \sum_{2\le m \le \sqrt H} \sum_{\substack{1\le i \le m\\ \gcd(i,m)=1 }} im \sum_{1\le k\le H/m^2} k
\\&= \sum_{1\le k\le H} k +  \sum_{2\le m \le \sqrt H} \sum_{1\le k\le H/m^2} m^2\varphi(m) k
\\& =  \sum_{1\le m \le \sqrt H} \sum_{1\le k\le H/m^2} m^2\varphi(m) k  
\\&= \dfrac{3}{2\pi^2} H^2 \log H +\eta H^2 + O(H^{5/3}(\log H)^{2/3}),
    \end{split}\end{align}
where we use Proposition~\ref{prp:kxv} in the last line.
Note that based on~\eqref{eqn:Mqr2}, this completes the proof of Corollary~\ref{cor:p}.

Therefore, by substituting~\eqref{eqn:Mqr1}, \eqref{eqn:Mqr2}, and~\eqref{eqn:kxy3} to \eqref{eqn:NM} and \eqref{eqn:Mqr}, we obtain
\begin{align}\begin{split}\label{eqn:omega0}
  N_2(H)&=4 \left[ \dfrac{12}{\pi^2} H^2\log H + 2\omega  H^2 +O(  H^{5/3}) - 2 \left(\dfrac{3}{2\pi^2} H^2 \log H +\eta H^2 + O(H^{5/3}(\log H)^{2/3})\right)   \right] +4H(2H+1)
  \\&= \dfrac{36}{\pi^2} H^2\log H + (8\omega +8-8\eta) H^2+O(H^{5/3} (\log H)^{2/3}).
\end{split}\end{align}
which completes our proof of Theorem~\ref{thm:2x2} after setting $8\omega +8-8\eta=\omega_0$.

We now prove Corollary~\ref{cor:givchar}. Fix an integer $\alpha$. Arguing similarly as in~\eqref{eqn:-p^2qr}, we have that our problem is equivalent to counting the number of integer tuples $(p,q,r)$ satisfying~\eqref{eqn:-p^2qr} with $|p|\le H-|\alpha|$ and $|q|,|r|\le H$. Next, we may assume $\alpha\ge 0$.

Following the arguments in~\eqref{eqn:NM}, we also exclude tuples $(p,q,r)$ such that $p=0$. In this case, there are $4H+1$ possible tuples $(p,q,r)$ such that this is true. Hence, by following similar sign arguments, we have \begin{equation}
    C_2(H;(x-\alpha)^2) = 4H+1+4M(H-\alpha,H),
\end{equation} where $M(H-\alpha,H)$ denotes the number of tuples $(p,q,r)$ with \begin{equation*}p^2=qr, \quad\quad 1\le q,r\le H,\quad 1\le p\le H-\alpha.\end{equation*}

Hence, by using Theorem~\ref{thm:MKH}, we obtain \begin{align}\begin{split}\label{eqn:omega1}
    C_2(H;(x-\alpha)^2) &= 4H+1 + 4\left( \dfrac{6}{\pi^2} H\log H + \omega  H +O(  H^{2/3})\right)
    \\&= \dfrac{24}{\pi^2} H\log H + (4\omega+4)H +O(  H^{2/3}).
\end{split} \end{align} Setting $\omega_1=4\omega+4$ completes our proof of Corollary~\ref{cor:givchar}.

\section{Proof of Theorem~\ref{thm:lowerbound}}
Consider the block matrix \[
A = \begin{pmatrix}
    B&C\\\bm{0}&D
\end{pmatrix},
\] with $B$, $C$ and $D$ are of size $2\times 2$, $2\times (n-2)$ and $(n-2)\times (n-2)$ respectively,  and $\bm{0}$ be the zero $(n-2)\times 2$ matrix, such that \begin{equation}\label{eqn:B}
    B=\alpha I_2 + \begin{pmatrix}
        -r &p\\-q&r
    \end{pmatrix},
\end{equation}
with $pq=r^2$ and $r>0$. We see that different choices of $(\alpha,p,q)$ give different matrix $B$.

We may compute \begin{align*}
\det(xI_2-B) &= (x-(\alpha-r))(x-(\alpha+r)) +pq 
\\ &= x^2 -2\alpha x +\alpha^2 -r^2+pq
\\ & = (x-\alpha)^2.
\end{align*} However, from~\eqref{eqn:B}, we may see that $\rank (\alpha I_2-B)=1$. Hence, $B$ is not diagonalizable.

We now count the number of choices of the entries such that $A$ is not diagonalizable. First, note that \[
\det(xI_n-A)=\det\begin{pmatrix}
    x I_2 -B &-C\\\bm{0}& xI_{n-2} -D
\end{pmatrix}=\det (xI_2-B) \det(xI_{n-2}-D),
\] which implies that $(x-\alpha)^2\mid \det(xI_{n}-A)$. We now compute $\rank(\alpha I_n - A)$, by first noting that  \[
\alpha I_n - A=\begin{pmatrix}
     \alpha I_2 -B & -C\\ \bm{0} &\alpha I_{n-2} -D
\end{pmatrix}.
\] Note that if $\alpha I_{n-2}-D$ is invertible, then  $\rank(\alpha I_n - A)=n-1$. 
Therefore, choosing the entries of the last $n-2$ columns (or $C$ and $D$) can be done in at least $H^{n(n-2)}$ ways (for each choice of $\alpha)$. Then, to pick $B$, we note that if we let $ |\alpha|, |p|,|q| \le H/2$, there are $\gg H\log H$ choices for $(p,q)$ based on~\eqref{eqn:H-alpha} such that $pq=r^2$ and at least $H$ choices of $\alpha$. Hence, we have 
\[
N_n(H)\gg H^{n^2-2n+2}\log H,
\] which completes the proof.

\end{document}